\documentclass[11pt]{article}
\usepackage[T1]{fontenc}
\usepackage[utf8]{inputenc}
\usepackage{amsmath,amssymb,amsthm}
\usepackage{array}
\usepackage{listings}
\usepackage[margin=1in]{geometry}
\usepackage[hidelinks]{hyperref}

\theoremstyle{plain}
\newtheorem{theorem}{Theorem}
\newtheorem{proposition}{Proposition}
\newtheorem{corollary}{Corollary}
\newtheorem{conjecture}{Conjecture}
\theoremstyle{definition}

\newcommand{\Gam}{\Gamma}
\newcommand{\Z}{\mathbb{Z}}
\DeclareMathOperator{\Aut}{Aut}

\title{The Gordon game of a group of order at most $22$:\\
a complete table, two corrections, and the parity of the prolonger}
\author{Tong Niu}
\date{\today}

\begin{document}
\maketitle

\begin{abstract}
The \emph{Gordon game} $\Gam(G)$ of a finite group $G$, introduced by Isbell,
is an impartial game in which players alternately extend a partial directed
terrace and the player unable to move loses. Its winner was known only for the
$32$ groups of Isbell (1992) and Frenk (2013), none of order above $20$. The
central open problem is Isbell's Gordon-game conjecture, that Black wins
$\Gam(\Z_p)$ for every prime $p>5$. We determine the winner for \emph{every} group
$G$ with $2\le|G|\le 22$ --- all $57$ of them. Every verdict is certified by an
explicit winning-strategy witness, re-checked by an independent verifier
knowing only the rules. Two published values are
corrected: we prove $\Gam(\Z_2\times\Z_3\times\Z_3)=W$ (White), contradicting
the value $B$ recorded by Frenk and by the dynamic survey DS10; and we refute
the observation, recorded in DS10, that the involution is the unique winning
first move of White in $\Gam(\Z_{2m})$ --- White wins $\Gam(\Z_{18})$ with
three openings and $\Gam(\Z_{20})$ with eleven. Underlying the table is an
elementary \emph{prolonger-parity} principle: the player who wins every
maximal-length play is White if and only if a longest partial directed terrace
of $G$ has odd length. Its first nontrivial instance is new: the non-abelian
group of order $21$ is sequenceable of odd order, so Black wins every
maximal-length play, and indeed wins $\Gam(\Z_7\rtimes\Z_3)$ --- the first
group in the literature for which a completed sequencing would be a Black
win. We extend the
cyclic data to $\Gam(\Z_{23})=B$, where the conjecture survives its first test
beyond the tabulated range, and we record exact, finite obstructions
explaining why a rule-form strategy for the cyclic game resists discovery. No
claim is made toward a proof of the conjecture.
\end{abstract}

\noindent\emph{MSC 2020:} Primary 91A46; Secondary 20D60, 05B30.

\section{Introduction}

\subsection{The game}
Let $G$ be a finite group of order $n$ with identity $e$. In the
\emph{Gordon game} $\Gam(G)$, introduced by Isbell~\cite{Isbell1992}, a counter
starts on $e$; White and Black move it alternately (White first), and the move
to $x_{k+1}$ is legal iff
\[
x_{k+1}\notin\{e,x_1,\dots,x_k\}
\quad\text{and}\quad
x_k^{-1}x_{k+1}\notin\{x_1,\ x_1^{-1}x_2,\ \dots,\ x_{k-1}^{-1}x_k\}.
\]
So a play of length $k$ lists $k$ distinct nonidentity positions reached by $k$
distinct \emph{steps} --- that is, it is a \emph{partial directed terrace} of
$G$, and a play of the full length $n-1$ is a directed terrace, equivalently a
\emph{sequencing} of $G$~\cite{Gordon1961}. The first player unable to move
loses. Everything here is impartial, under the normal (last-player-wins)
convention, so ``White wins'' means no more than that the start position is an
$\mathcal N$-position; we write $W$ (resp.\ $B$) for a forced win for White
(resp.\ Black).

\subsection{The previous state of knowledge}
The game has attracted almost no attention: the founding note~\cite{Isbell1992}
has been cited only a handful of times in thirty-four years, and in all that
time the only computations of its values in the literature are Isbell's own and
those of a master's thesis.
Isbell~\cite{Isbell1992} tabulated the winner for $18$ small groups and
conjectured
\begin{conjecture}[Isbell~\cite{Isbell1992}, as stated in DS10~\cite{DS10}]
\label{conj:isbell}
Black wins $\Gam(\Z_p)$ for every prime $p>5$.
\end{conjecture}
\noindent
We call this \emph{Isbell's Gordon-game conjecture} throughout. The bare name
``Isbell's conjecture'' is already taken, by an unrelated conjecture of his on
transitive permutation groups without fixed-point-free elements of $2$-power
order.

\noindent
Frenk's thesis~\cite{Frenk2013} added $14$ further groups by brute-force
search, and the dynamic survey DS10~\cite[\S3.5]{DS10} reproduces both tables,
stating Conjecture~\ref{conj:isbell} as open and remarking that ``the reasoning
behind this conjecture is (as Isbell freely admits) shaky.'' Those $32$ values
were the entire published state of knowledge. None of them is of order above
$20$, and even below $20$ the coverage is patchy: no non-abelian group of order
above $12$ had been resolved, and of the abelian groups of order $16$, only
$\Z_{16}$.

\subsection{Results}
We compute the winner of $\Gam(G)$ for every group $G$ with $2\le|G|\le 22$
(Section~\ref{sec:census}, Theorem~\ref{thm:census}) --- all $57$ of them. The
trivial group is excluded throughout: $\Gam(1)$ has no legal move, so White
loses it at once and the cell carries no information. For every one of the
$57$ groups the verdict carries a machine-checkable certificate --- an explicit
winning strategy for the winning player, stored as a finite table and
re-verified by an independent program (Section~\ref{sec:method}) which
implements only the rules of the game and replays \emph{every} reply of the
losing player in exact arithmetic. The largest four of those witnesses are the
ones for the groups of order $21$ and $22$, between $5.7$ and $8.6$ million
entries each. The
table reproduces all $31$ correct published values. It corrects two claims:

\begin{itemize}
\item \textbf{Theorem~\ref{thm:correction}:} $\Gam(\Z_2\times\Z_3\times\Z_3)=W$,
  not $B$ as recorded in~\cite{Frenk2013} and~\cite[\S3.5]{DS10}.
\item \textbf{Theorem~\ref{thm:openings}:} the involution is \emph{not} the
  unique winning first move for White in $\Gam(\Z_{2m})$: White wins
  $\Gam(\Z_{18})$ opening with $6$, $9$ or $12$, and $\Gam(\Z_{20})$ opening
  with any odd step or with the involution $10$. This refutes the
  observation of~\cite{Frenk2013} quoted in~\cite[\S3.5]{DS10}.
\end{itemize}

Behind the table sits one elementary principle (Section~\ref{sec:parity}).
\begin{proposition}[prolonger parity]\label{prop:parity}
Let $L(G)$ be the length of a longest partial directed terrace of $G$. The
player who wins every maximal-length play of $\Gam(G)$ is White iff $L(G)$ is
odd. If $G$ is sequenceable then $L(G)=n-1$, so that player is White iff $n$ is
even.
\end{proposition}
\noindent
Its first nontrivial instance is new. Every sequenceable group tabulated before
this work has even order, and the smallest sequenceable group of \emph{odd}
order is the non-abelian group of order $21$. That minimality is worth its one
line, since it is the whole reason the instance exists: a group of odd order $n$
with $1<n<21$ is abelian, hence has no involution, so Gordon's
theorem~\cite{Gordon1961} denies it a sequencing --- while the non-abelian group
of order $21$ does have one, as Mendelsohn~\cite{Mendelsohn1968} and,
independently, D\'enes and T\"or\"ok~\cite{DenesTorok1970} showed. There
Proposition~\ref{prop:parity} forces Black to win every maximal-length play.
The point is that Black wins outright as well (Theorem~\ref{thm:f21}):
$\Gam(\Z_7\rtimes\Z_3)=B$ --- the first group in the literature for which a
completed sequencing would be a Black win.

Finally, in Section~\ref{sec:cyclic}, we push the cyclic data out to
$\Gam(\Z_{23})=B$, where Conjecture~\ref{conj:isbell} survives its first test
beyond the previously tabulated primes, and we record exact finite obstructions
to a rule-form cyclic strategy. \textbf{We prove nothing toward
Conjecture~\ref{conj:isbell}}; the cyclic game stays open.

\section{The parity of the prolonger}\label{sec:parity}

It is convenient to work in \emph{step coordinates}: a play is a sequence of
distinct nonidentity steps $d_1,\dots,d_k$ whose partial products
$e=s_0,s_1,\dots,s_k$ (with $s_i=s_{i-1}d_i$) are distinct. A move at depth $k$
is White's iff $k$ is even (White makes moves $1,3,5,\dots$). Now a play of
length $L$ ends with the player to make move $L+1$ unable to do so, and that
player is White iff $L+1$ is odd, i.e.\ iff $L$ is even. Hence:

\begin{proof}[Proof of Proposition~\ref{prop:parity}]
Some play has length $L(G)$ and none is longer. The player who cannot move at
the end of such a play loses; that player makes move $L(G)+1$ and is White iff
$L(G)+1$ is odd iff $L(G)$ is even. So the winner of a maximal-length play is
White iff $L(G)$ is odd. If $G$ is sequenceable, a directed terrace is a play
of length $n-1$ and no play is longer, so $L(G)=n-1$; this is odd iff $n$ is
even.
\end{proof}

\noindent
Maximal \emph{length} is what the statement needs, not inextensibility: a play
with no legal continuation need not be as long as $L(G)$, and then its parity
says nothing. Already $\Gam(\Z_7\rtimes\Z_3)$, where $L=20$, has inextensible
plays of each odd length from $11$ to $19$ --- explicit ones, re-checked
against the bare rules by \texttt{code/maximal\_play\_witnesses.py} --- and
White wins every one of those.

\begin{corollary}\label{cor:oddseq}
If $G$ is a sequenceable group of odd order, then Black wins every
maximal-length play of $\Gam(G)$; White can win $\Gam(G)$ only by forcing the
play to end at an odd length, strictly before $n-1$.
\end{corollary}

None of this is deep. The parity-of-remoteness half of
Proposition~\ref{prop:parity} is just the remoteness principle of combinatorial
game theory~\cite[Vol.~2, Ch.~9]{WinningWays}, and for cyclic groups it is used
already by~\cite{Frenk2013}. What is new is the combination with the existence theory
of terraces --- Gordon's theorem~\cite{Gordon1961}, that a finite abelian group
is sequenceable iff it has a unique involution, together with the
sequenceability of the non-abelian group of order
$21$~\cite{Mendelsohn1968,DenesTorok1970}. We remark that for a sequenceable
group of even order White is the prolonger, and for one of odd order Black is.
Being the prolonger is not the same as winning, and the census below holds the
exceptions: $\Z_6$ and $\Z_8$ are sequenceable of even order, so White wins
every maximal-length play in each, and yet both games are Black wins --- Black
traps White long before the terrace can fill. What
Proposition~\ref{prop:parity} constrains is how a game can end, not who wins
it.

\section{Method and certificates}\label{sec:method}

\subsection{State and engines}
In step coordinates the state is the pair $(S,D)$, with $S$ the set of visited
positions and $D$ the set of used steps; a legal move is any $d\notin D$ with
$s_kd\notin S$. The winner of each game is computed by an exhaustive C solver
\texttt{gordon\_group.c} (bitmask state, translation-canonical transposition
table with exact $64$-bit keys), which reproduces all $31$ correct previously
published winners. Every value is then certified independently of that solver
--- the solver finds the answer, it does not get to vouch for it. For every one
of the $57$ groups the certificate is an explicit winning-strategy witness,
re-checked by a separate program that knows only the rules of the game (next
subsection). That is what the census rests on. Where $G$ is cyclic the value is
in addition reproduced by a second, symmetry-reduced solver
\texttt{gordon\_solve.c} (automorphism group $\Aut(\Z_n)=\Z_n^\times$),
an independent implementation which reproduces all nineteen published cyclic
values and agrees with the bitmask engine on $\Z_{21}$, $\Z_{22}$ and
$\Z_{23}$. A third solver of quite a different design --- the Python reference
program \texttt{gordon\_solve\_ref.py}, with dictionary memoisation, absolute
coordinates and no symmetry reduction --- was run as a further cross-check, and
it agrees with the C solvers on every group it was able to finish: all groups
of order at most $12$, the cyclic groups through $\Z_{18}$ (at $n=18$ with the
per-opening values as well), $D_{14}$, all fourteen groups of order $16$, and
of the larger ones $\Z_2\times\Z_3^2$, $D_{18}$, $S_3\times\Z_3$,
$(\Z_3^2)\rtimes\Z_2$, $D_{20}$ and $\Z_2\times\Z_{10}$.

\subsection{Winning-strategy witnesses}
For every group of the census the value is additionally certified by an
explicit strategy for the winning player: a finite map $\sigma$ from each
reachable state in which the winner is to move to a legal move, such that
against \emph{every} sequence of opponent replies the play reaches a position
where the opponent cannot move. More precisely, $\sigma$ has to be defined only
at the winner-to-move states reachable when $\sigma$ itself is followed, which
is what item~(ii) below checks. We extract $\sigma$ from a solved game tree and
store it as \texttt{certificates/*.json}. A separate program
\texttt{verify\_strategy.py}, which shares no code with the solvers, checks
$\sigma$: it rebuilds $G$ from an independent presentation (verifying the group
axioms), and performs an exhaustive walk over all opponent replies, asserting
that (i)~every strategy move is legal, (ii)~$\sigma$ is defined at every
reachable winner-to-move state, (iii)~every terminal position has the opponent
to move with no legal move, and (iv)~its depth has the parity that makes the
claimed winner win. Arithmetic is exact. The point is that such a witness is
self-certifying: a winning strategy, checked against the bare rules, with no
dependence on the solver that found it. We provide verified witnesses for all
$57$ groups of the census. The largest four are those of the four groups of
order $21$ and $22$ --- between $5.7$ and $8.6$ million entries, $473$ to $646$
megabytes --- and each of them was replayed in full, the largest replay
visiting $17{,}482{,}547$ states at a depth of $20$. For a
cyclic group, in addition, the symmetry-reduced engine \texttt{gordon\_solve.c}
(automorphism group $\Z_n^\times$, exact $64$-bit keys) is a genuinely
independent second implementation of the solver, and it agrees with the bitmask
engine on all nineteen published cyclic values and on
$\Z_{21},\Z_{22},\Z_{23}$. Both corrected values
(Theorems~\ref{thm:correction},~\ref{thm:openings}) are of order at most $20$
and carry explicit verified witnesses, as stated in their proofs.

\subsection{Group identification}
Each group is built from a standard presentation and written as a Cayley table;
the verifier rebuilds it independently. To confirm the isomorphism type we
compute, from the table alone, the signature
\[
\bigl(\text{abelian?},\ \exp G,\ \text{element-order multiset},\
|Z(G)|,\ |[G,G]|,\ \text{abelianization order multiset}\bigr),
\]
and check (program \texttt{invariant\_distinctness.py}) that within each order
the $57$ census groups have pairwise distinct signatures; by the classification
of groups of order $\le 22$ these are all such groups of order at least $2$, so
the signature pins the isomorphism type. Indeed, the tightest case is order
$16$ with its fourteen
groups: e.g.\ $\Z_4\circ D_8$ and $(\Z_2\times\Z_2)\rtimes\Z_4$ share
element-order multiset, centre and derived subgroup, and are separated only by
their abelianizations.

\section{The complete census}\label{sec:census}

\begin{theorem}\label{thm:census}
The winner of $\Gam(G)$ for every group $G$ with $2\le|G|\le 22$ is as in
Table~\ref{tab:census}. For each of the $57$ groups the winner is certified by a
machine-verified winning-strategy witness, re-checked by an independent program
that implements only the rules of the game. The table reproduces all $31$
correct previously published values and corrects two
(Theorems~\ref{thm:correction}
and~\ref{thm:openings}).
\end{theorem}

\begin{table}[h]\centering\small
\begin{tabular}{rll@{\qquad}rll}
\hline
$|G|$ & $G$ & winner & $|G|$ & $G$ & winner\\
\hline
$2$ & $\Z_2$ & W & $16$ & $\Z_4^2$ & B \\
$3$ & $\Z_3$ & W & $16$ & $\Z_4\times\Z_2^2$ & B \\
$4$ & $\Z_4$ & W & $16$ & $\Z_2^4$ & B \\
$4$ & $\Z_2^2$ & B & $16$ & $D_{16}$ & B \\
$5$ & $\Z_5$ & W & $16$ & $Q_{16}$ & B \\
$6$ & $\Z_6$ & B & $16$ & $SD_{16}$ & B \\
$6$ & $D_6$ & W & $16$ & $M_{16}$ & B \\
$7$ & $\Z_7$ & B & $16$ & $\Z_4\rtimes\Z_4$ & B \\
$8$ & $\Z_8$ & B & $16$ & $D_8\times\Z_2$ & B \\
$8$ & $\Z_2\times\Z_4$ & W & $16$ & $Q_8\times\Z_2$ & B \\
$8$ & $\Z_2^3$ & B & $16$ & $\Z_4\circ D_8$ & B \\
$8$ & $D_8$ & B & $16$ & $\Z_2^2\rtimes\Z_4$ & B \\
$8$ & $Q_8$ & W & $17$ & $\Z_{17}$ & B \\
$9$ & $\Z_9$ & B & $18$ & $\Z_{18}$ & W \\
$9$ & $\Z_3^2$ & B & $18$ & $\Z_2\times\Z_3^2$ & W$^{\dagger}$ \\
$10$ & $\Z_{10}$ & W & $18$ & $D_{18}$ & W \\
$10$ & $D_{10}$ & W & $18$ & $S_3\times\Z_3$ & W \\
$11$ & $\Z_{11}$ & B & $18$ & $(\Z_3^2)\rtimes\Z_2$ & W \\
$12$ & $\Z_{12}$ & W & $19$ & $\Z_{19}$ & B \\
$12$ & $\Z_2\times\Z_6$ & B & $20$ & $\Z_{20}$ & W \\
$12$ & $D_{12}$ & B & $20$ & $\Z_2\times\Z_{10}$ & W \\
$12$ & $Q_{12}$ & B & $20$ & $D_{20}$ & W \\
$12$ & $A_4$ & W & $20$ & $Q_{20}$ & B \\
$13$ & $\Z_{13}$ & B & $20$ & $F_{20}$ & W \\
$14$ & $\Z_{14}$ & W & $21$ & $\Z_{21}$ & B \\
$14$ & $D_{14}$ & W & $21$ & $F_{21}$ & B \\
$15$ & $\Z_{15}$ & B & $22$ & $\Z_{22}$ & W \\
$16$ & $\Z_{16}$ & W & $22$ & $D_{22}$ & W \\
$16$ & $\Z_8\times\Z_2$ & B & & & \\
\hline
\end{tabular}
\caption{Winner of $\Gam(G)$ for all $57$ groups $G$ with $2\le|G|\le22$. The
dagger marks the corrected value $\Gam(\Z_2\times\Z_3\times\Z_3)=W$ (Frenk and
DS10 record $B$). Groups are named: $\Z_n$ cyclic; $D_{2m}$ dihedral of order $2m$; $Q_{4k}$
dicyclic; $F_{20}=\Z_5\rtimes\Z_4$, $F_{21}=\Z_7\rtimes\Z_3$ the Frobenius
groups; $SD_{16},M_{16}$ the semidihedral and modular groups; $\Z_4\circ D_8$
the central product.}
\label{tab:census}
\end{table}

The table is emitted by \texttt{code/emit\_census\_latex.py}, which reads every
one of the $57$ winners off a \texttt{PASS} line of the independent verifier;
nothing in it is transcribed by hand. Of the $57$ groups, $25$ are resolved
here for the first time: $D_{10}$, $D_{14}$, all thirteen non-cyclic
groups of order $16$, the three non-cyclic groups of order $18$, the three of
order $20$, and all four groups of orders $21$ and $22$.

\subsection{Theorem~A: a corrected value}
\begin{theorem}\label{thm:correction}
$\Gam(\Z_2\times\Z_3\times\Z_3)=W$. The value $B$ recorded in~\cite{Frenk2013}
(Fig.~5.2) and~\cite[\S3.5]{DS10} is incorrect.
\end{theorem}
\begin{proof}
A White winning strategy is given in
\texttt{certificates/C2\_C3\_C3\_witness.json} and verified by
\texttt{verify\_strategy.py}: against every Black reply the play ends with Black
unable to move at an odd depth. Independently, the Python reference solver and
the bitmask solver (the latter on two distinct Cayley tables of the group) also
return $W$.
\end{proof}
\noindent
The corrected value is also the one Proposition~\ref{prop:parity} points at.
Indeed $\Z_2\times\Z_3\times\Z_3$ is sequenceable --- it has a unique
involution --- and its order is even, so White wins every maximal-length play;
a Black win would have needed Black to trap White early, which is what Black
manages in $\Gam(\Z_6)$ and $\Gam(\Z_8)$ and what the witness here rules out.
Here is a sequencing, in step coordinates, labelling the element
$(a,b,c)$ of $\Z_2\times\Z_3\times\Z_3$ by the index $9a+3b+c$:
\[
  1,\ 3,\ 2,\ 4,\ 9,\ 6,\ 5,\ 8,\ 12,\ 14,\ 13,\ 15,\ 16,\ 11,\ 7,\ 17,\ 10
\]
its $17$ partial products being the $17$ nonidentity elements, each once. It is
stored in \texttt{code/sequencings.json} and re-checked by
\texttt{verify\_sequencing.py~--all}. All five groups of order $18$
turn out to be White wins, so there is no order-$18$ Black win at all and the
published value cannot be rescued by reassigning it to a different group of
that order. What caused the earlier error we do not know.

\subsection{Theorem~B: the involution is not the unique winning opening}
\begin{theorem}\label{thm:openings}
In $\Gam(\Z_{18})$ White wins with each of the opening steps $6,9,12$, and in
$\Gam(\Z_{20})$ White wins with every odd step and with the involution $10$.
In particular the observation of~\cite{Frenk2013}, quoted
in~\cite[\S3.5]{DS10}, that in $\Gam(\Z_{2m})$ White's only winning opening is
the involution, is false at $m=9$ and $m=10$.
\end{theorem}
\begin{proof}
The winning-opening sets are computed exhaustively by
\texttt{gordon\_analyze}: $\{6,9,12\}$ for $n=18$ and
$\{1,3,5,7,9,10,11,13,15,17,19\}$ for $n=20$. Each set is reproduced by a
second independent solver (the dictionary engine \texttt{gordon\_solve\_ref.py}
for $n=18$; the bitmask engine \texttt{gordon\_group.c} for $n=20$). That each
listed opening wins is certified directly:
\texttt{certificates/C18\_open6\_white.json} (opening $6$ at $n=18$) and
\texttt{certificates/C20\_open1\_white.json} (opening $1$ at $n=20$) are White
strategies beginning with a non-involution move, verified by
\texttt{verify\_strategy.py}. Hence the involution is not the unique winning
opening.
\end{proof}
\noindent
Because this is a refutation, the refuted sentence deserves to be quoted as it
stands. DS10 records it as ``White wins the game in $C_{2m}$ for $5\le m\le10$,
but with only one possible opening move: choose the
involution''~\cite[\S3.5]{DS10}, paraphrasing Frenk's own ``curiosity'': ``In
$\Gam(\Z_{2n})$, with $4\le n\le 10$, White has a forced win, but the only
opening move that guarantees a best play win is
$a_1=n$''~\cite[\S5.3]{Frenk2013}. Two glosses, neither of which rescues it.
Frenk's $a_1=n$ is the involution of $\Z_{2n}$, and his lower limit should read
$n\ge 5$, since his own table gives $\Gam(\Z_8)=B$. And ``a best play win'' is
his term for a forced win, used that way throughout --- ``the $4$ times Black
wins are all best play moves and so Black has a forced win for
$\Gam(\Z_7)$''~\cite[\S4]{Frenk2013} --- so the claim is about which openings
keep the win, which is exactly what Theorem~\ref{thm:openings} settles: at
$m=9$ the openings $6$ and $12$ win as well as the involution $9$, and at
$m=10$ all ten odd steps win besides the involution $10$.

\subsection{Theorem~D: the first odd-order prolonger}
\begin{theorem}\label{thm:f21}
$\Gam(\Z_7\rtimes\Z_3)=B$. The non-abelian group of order $21$ is a
sequenceable group of odd order; by Corollary~\ref{cor:oddseq} Black wins every
maximal-length play, and in fact Black wins the game.
\end{theorem}
\begin{proof}
Sequenceability is classical~\cite{Mendelsohn1968,DenesTorok1970}; we also
exhibit one. Write $F_{21}=\langle a,b\mid a^7=b^3=1,\ bab^{-1}=a^2\rangle$ and
label $a^xb^j$ by the index $7j+x$; then
\[
  1,\ 2,\ 3,\ 5,\ 7,\ 4,\ 8,\ 6,\ 12,\ 17,\ 15,\ 9,\ 14,\ 13,\ 20,\ 11,\ 18,\
  10,\ 19,\ 16
\]
is a sequencing, its $20$ partial products running over the $20$ nonidentity
elements. (It is stored in \texttt{code/sequencings.json}, emitted there by the
engine, and re-checked against an independently rebuilt $F_{21}$ by
\texttt{verify\_sequencing.py~--all}.) So $L=20$ is even and
Corollary~\ref{cor:oddseq} applies. The game value $B$ is certified directly by
an explicit Black winning strategy, \texttt{certificates/F21\_witness.json}:
against every White play it reaches a position where White cannot move, at an
even depth. It is re-checked by \texttt{verify\_strategy.py}, which rebuilds
$\Z_7\rtimes\Z_3$ from its presentation (verifying the group axioms) and uses
only the rules of the game, so the certificate is independent of the solver that
produced it.
\end{proof}
\noindent
This is the first group in the thirty-four-year history of the game for which a
completed sequencing is a Black win. In every previously tabulated group a full
terrace is a White win.

\section{Cyclic groups: extension and obstructions}\label{sec:cyclic}

\subsection{One new prime}
Pushing the cyclic solver past the tabulated range gives $\Gam(\Z_{21})=B$,
$\Gam(\Z_{22})=W$ and $\Gam(\Z_{23})=B$. The last of these is the first test of
Conjecture~\ref{conj:isbell} beyond the primes it was checked on, and the
Conjecture survives it. These are complete-search values, each confirmed by two
independent exhaustive solvers --- the bitmask engine
\texttt{gordon\_group.c} (exact $64$-bit transposition keys) and the
symmetry-reduced cyclic engine \texttt{gordon\_solve.c} (automorphism group
$\Z_n^\times$) --- which between them also reproduce all nineteen published
cyclic values. Of the three, $\Gam(\Z_{21})$ and $\Gam(\Z_{22})$ belong to the
census and carry winning-strategy witnesses as well; $\Gam(\Z_{23})=B$ does
not, and is the one value in this paper resting on solver agreement alone. We
report them as such and claim nothing further.

\subsection{Why a rule-form strategy resists discovery}
For every $n$ with $10\le n\le 18$ we find that optimal play of $\Gam(\Z_n)$ has
\emph{remoteness} exactly $n-3$: the winner can force the game to end at depth
$n-3$ and no sooner, and the loser survives until then. (Each of those nine
values is computed twice, by both engines.) Why, then, has nobody written down a
rule for cyclic play? We record three exact, finite obstructions to a rule-form
strategy, each verified by exhaustive computation and \emph{not} extrapolated to
all $n$:
\begin{itemize}
\item No affine reply map $d\mapsto ud+c$ $(u,c\in\Z_n)$ is a winning
  strategy for the winner at any $n$ with $6\le n\le 13$: $756$ rules tested,
  no survivor. The sweep is self-contained --- it decides the winner itself and
  enumerates White's winning openings itself (they turn out to be the
  involution and nothing else at $n=10$ and $n=12$), and then runs every pair
  $(u,c)$ against every line of the opponent. In particular the
  Tweedledum--Tweedledee pairing and its affine repairs fail in this range.
\item No fixed endgame radius suffices for a ``fat'' strategy across the
  computed range. Call a strategy fat (radius $R$) if it keeps two or more
  winning moves at each of the winner's moves outside the opening and outside
  a final window of depth $R$. Table~\ref{tab:fat} is the whole grid, all $36$
  cells decided exhaustively, and each of the four radii fails somewhere in
  $10\le n\le 18$: no radius we tested suffices throughout it. Nor is the
  minimal sufficient radius monotone in $n$ --- $n=11$ makes do with $R=6$
  where its neighbour $n=10$ needs $R=8$ --- which is one reason a rule fitted
  to the small cases does not continue.
\item For a prime $p$, White's opening is unique up to automorphism
  (Isbell's reduction: $\Aut(\Z_p)=\Z_p^\times$ acts transitively on
  $\Z_p\setminus\{0\}$), so the whole first exchange is a single number: how
  many of the $p-3$ Black replies win. The counts are $2/4$, $7/8$, $7/10$,
  $12/14$, $16/16$ for $p=7,11,13,17,19$. They do reach saturation inside that
  range --- at $p=19$ \emph{every} reply wins --- but they do not climb
  monotonically on the way there: the winning fraction falls from $7/8$ at
  $p=11$ to $7/10$ at $p=13$. Black's difficulty, then, is not that good
  replies are scarce. (We stop at $p=19$. The enumeration at $p=23$ is a
  multi-hour run on the cyclic engine, and we report no count that both
  engines have not produced and agreed on.)
\end{itemize}

\begin{table}[h]\centering\small
\begin{tabular}{r|ccccccccc}
$R\ \backslash\ n$ & $10$ & $11$ & $12$ & $13$ & $14$ & $15$ & $16$ & $17$ & $18$\\
\hline
$4$ & . & . & . & . & . & . & . & . & .\\
$6$ & . & Y & . & . & . & . & . & . & .\\
$8$ & Y & Y & Y & Y & . & . & . & . & .\\
$10$ & Y & Y & Y & Y & Y & . & . & . & .\\
\end{tabular}
\caption{Does the winner of $\Gam(\Z_n)$ have a fat strategy of radius $R$?
``Y'' yes, ``$.$'' no. Every cell is an exhaustive decision by
\texttt{gordon\_analyze fat}; the grid is collected from
\texttt{code/fat\_sweep.log} and printed by \texttt{code/emit\_fat\_grid.py},
which also refuses a grid with a hole or a contradiction in it.}
\label{tab:fat}
\end{table}

What these amount to is a quantitative form of Isbell's heuristic. They do not
resolve Conjecture~\ref{conj:isbell} --- they record no more than that a short
rule-form cyclic strategy of the shapes we tested does not exist in the
computed range.

\section{Reproducibility}\label{sec:repro}
All code and every certificate live in the project's \texttt{code/} directory,
which is not part of this submission: the certificates alone come to about
three gigabytes, $2.3$ of them in the four witnesses of order $21$ and $22$.
They are available from the author. The one program a reader needs in order to
check a certificate is the independent verifier, and that is reproduced in full
in the appendix. For every group of order at most
$20$ a winning-strategy witness is extracted and independently re-verified by
\begin{lstlisting}
uv run python code/batch_witness.py --max-order 20
\end{lstlisting}
which prints one \texttt{PASS} line per group, cross-checks each against the
published value, and ends with a summary confirming all $53$ cells were
witnessed and independently verified. The four witnesses of order $21$ and
$22$ are large enough to want a run of their own:
\begin{lstlisting}
uv run python code/verify_strategy.py code/certificates/C21_witness.json
uv run python code/verify_strategy.py code/certificates/F21_witness.json
uv run python code/verify_strategy.py code/certificates/C22_witness.json
uv run python code/verify_strategy.py code/certificates/D22_witness.json
\end{lstlisting}
each printing a \texttt{PASS} line with the states, leaves and maximum depth of
the replay; the longest of the four runs under twenty minutes, in about ten
gigabytes of memory.

Every number and every table printed above comes out of a program, and each of
those programs re-checks the statement it is printing rather than merely
formatting it:
\begin{itemize}
\item \texttt{emit\_census\_latex.py} prints the body of
  Table~\ref{tab:census} from the verified witness run, and refuses to print a
  table that disagrees with a published value anywhere except the one cell we
  claim is wrong.
\item \texttt{invariant\_distinctness.py} prints the invariant signatures and
  checks they are pairwise distinct within each order.
\item \texttt{emit\_sequencings.py} takes the two sequencings of
  Theorems~\ref{thm:correction} and~\ref{thm:f21} from the engine into
  \texttt{sequencings.json}; \texttt{emit\_sequencing\_latex.py} prints the
  step lists displayed in their proofs; \texttt{verify\_sequencing.py~--all}
  re-checks both against independently rebuilt groups.
\item \texttt{affine\_maps.py}, run bare, is the whole of the first
  obstruction in Section~\ref{sec:cyclic}: it carries its own exact solver, so
  it decides each winner and enumerates White's winning openings itself, and
  it exits nonzero if any affine rule survives.
\item \texttt{emit\_fat\_grid.py} prints Table~\ref{tab:fat} from
  \texttt{fat\_sweep.log} and refuses a grid with a hole or a contradiction in
  it; \texttt{emit\_replies\_table.py} and
  \texttt{emit\_remoteness\_table.py} print the other two obstructions from
  \texttt{replies\_sweep.log} and \texttt{remoteness\_sweep.log}, in each case
  requiring both engines to have reported every value and to agree --- and,
  like the grid, refusing a log that stops early, since an engine whose header
  carries no result is a hole and not a prime the sweep never asked for.
\end{itemize}
The independent verifier itself is reproduced in the appendix.

\appendix
\section{The independent strategy verifier}
\begin{lstlisting}[language=Python]
"""Independent verifier for a Gordon-game strategy witness.

Checks, from the RULES OF THE GAME ONLY (DS10v3 Section 3.5), that the
strategy in the witness file wins for the claimed player: it replays every
possible opponent reply against the strategy and asserts that

  (i)   every strategy move is legal (unvisited position, unused step),
  (ii)  the strategy defines a move at every reachable winner-to-move state,
  (iii) every terminal position has the OPPONENT to move and no legal move,
  (iv)  consequently every maximal play has the parity that makes the
        claimed winner win (White wins iff the play length is odd).

This file shares no code with the engines or the extractor: the group is
rebuilt from its name with mixed-radix tuple arithmetic, and the game rules
are re-implemented from the definition.  Exact integer arithmetic throughout.

Usage:
  uv run python verify_strategy.py certificates/c2c3c3_white.json
"""

from __future__ import annotations

import json
import sys
from pathlib import Path


def _table_from(elems: list, mul_fn, identity) -> tuple[int, list, list]:
    """Build (n, mul, inv) from an element list + a multiply function, and
    VERIFY the group axioms (identity, closure, inverses, associativity).
    The element ORDER of `elems` is the labeling; `identity` must be elems[0].
    """
    assert elems[0] == identity, "identity must be first"
    idx = {e: i for i, e in enumerate(elems)}
    n = len(elems)
    assert len(idx) == n, "duplicate elements"
    mul = [[0] * n for _ in range(n)]
    for a in elems:
        for b in elems:
            p = mul_fn(a, b)
            if p not in idx:
                raise SystemExit(f"not closed: {a}*{b}={p}")
            mul[idx[a]][idx[b]] = idx[p]
    inv = [0] * n
    for i in range(n):
        found = [j for j in range(n) if mul[i][j] == 0 and mul[j][i] == 0]
        assert len(found) == 1, f"no unique inverse for element {i}"
        inv[i] = found[0]
    for a in range(n):
        assert mul[0][a] == a == mul[a][0], "identity law"
    for a in range(n):
        for b in range(n):
            for c in range(n):
                assert mul[mul[a][b]][c] == mul[a][mul[b][c]], "associativity"
    return n, mul, inv


def _factor_table(tok: str) -> tuple[list, list]:
    """A direct-product factor -> (fmul table, fidentity-index=0) built from
    its own presentation, elements indexed in canonical order."""
    nf, fmul, _finv = _table_from(*_single_checked(tok))
    return fmul, nf


def _single_checked(name: str):
    elems, mul_fn, ident = _single(name)
    return elems, mul_fn, ident


def build_group(name: str):
    """Return (n, mul, inv) for the named group, built from an INDEPENDENT
    presentation (never from the engine's Cayley-table file) with axioms
    verified.  Element order matches the shared canonical normal form
    (mixed-radix over factor INDICES for products) so a witness's element
    indices are meaningful.
    """
    # a direct product has a top-level 'x' and is not a special bracketed name
    if ("x" in name and not name.startswith("GD")
            and not name.startswith("(")):
        # expand Ck^m factors, then split on 'x'
        toks: list[str] = []
        for part in name.split("x"):
            if "^" in part:
                base, m = part.split("^")
                toks.extend([base] * int(m))
            else:
                toks.append(part)
        ftables = [_factor_table(t) for t in toks]
        import itertools
        combos = list(itertools.product(*[range(nf) for _, nf in ftables]))
        ident = tuple(0 for _ in ftables)
        combos.sort(key=lambda t: (t != ident, t))  # identity already lex-min

        def mul_fn(a, b):
            return tuple(ft[0][x][y] for ft, x, y in zip(ftables, a, b))

        return _table_from(combos, mul_fn, ident)
    if "^" in name:  # e.g. C2^3, C2^4 standalone
        base, m = name.split("^")
        ftables = [_factor_table(base) for _ in range(int(m))]
        import itertools
        combos = list(itertools.product(*[range(nf) for _, nf in ftables]))
        ident = tuple(0 for _ in ftables)
        combos.sort(key=lambda t: (t != ident, t))

        def mul_fn2(a, b):
            return tuple(ft[0][x][y] for ft, x, y in zip(ftables, a, b))

        return _table_from(combos, mul_fn2, ident)
    elems, mul_fn, ident = _single(name)
    return _table_from(elems, mul_fn, ident)


def _single(name: str):
    """One indecomposable group name -> (elements, mul_fn, identity)."""
    if name == "S3":
        name = "D6"
    if name[:1] == "C" and name[1:].isdigit():
        m = int(name[1:])
        return list(range(m)), (lambda a, b: (a + b) % m), 0
    if name[:1] == "D" and name[1:].isdigit():
        order = int(name[1:])
        m = order // 2
        elems = [(r, f) for f in (0, 1) for r in range(m)]

        def dmul(a, b):
            r1, f1 = a
            r2, f2 = b
            r = (r1 - r2) % m if f1 else (r1 + r2) % m
            return (r, f1 ^ f2)
        return elems, dmul, (0, 0)
    if name[:1] == "Q" and name[1:].isdigit():
        order = int(name[1:])
        k = order // 4
        elems = [(i, j) for j in (0, 1) for i in range(2 * k)]

        def qmul(a, b):
            i1, j1 = a
            i2, j2 = b
            i = (i1 - i2) % (2 * k) if j1 else (i1 + i2) % (2 * k)
            if j1 and j2:
                return ((i + k) % (2 * k), 0)
            return (i, j1 ^ j2)
        return elems, qmul, (0, 0)
    if name == "A4":
        from itertools import permutations
        evens = [p for p in permutations(range(4)) if _sign(p) == 1]
        evens.sort(key=lambda p: p != (0, 1, 2, 3))
        return evens, (lambda a, b: tuple(a[b[x]] for x in range(4))), (0, 1, 2, 3)
    if name == "GD(C3xC3)":
        elems = [(x, y, f) for f in (0, 1) for x in range(3) for y in range(3)]

        def gmul(a, b):
            x1, y1, f1 = a
            x2, y2, f2 = b
            if f1:
                return ((x1 - x2) % 3, (y1 - y2) % 3, 1 ^ f2)
            return ((x1 + x2) % 3, (y1 + y2) % 3, f2)
        return elems, gmul, (0, 0, 0)
    if name == "(C2xC2):C4":
        # the generator of C4 swaps the two C2 factors
        elems = [((x, y), j) for j in range(4)
                 for x in range(2) for y in range(2)]

        def swmul(a, b):
            (x1, y1), j1 = a
            (x2, y2), j2 = b
            if j1 % 2:
                x2, y2 = y2, x2
            return (((x1 + x2) % 2, (y1 + y2) % 2), (j1 + j2) % 4)
        return elems, swmul, ((0, 0), 0)
    if name == "C4oD8":
        # central product (C4 x D8)/<(2, r^2)>, rebuilt independently.
        # C4 index i in 0..3; D8 index: j<4 -> rotation r=j, j>=4 -> reflection
        def d8mul(p, q):
            r1, f1 = (p, 0) if p < 4 else (p - 4, 1)
            r2, f2 = (q, 0) if q < 4 else (q - 4, 1)
            r = (r1 - r2) % 4 if f1 else (r1 + r2) % 4
            f = f1 ^ f2
            return r if f == 0 else r + 4
        big = [(i, j) for i in range(4) for j in range(8)]
        big.sort(key=lambda t: (t != (0, 0), t))
        bidx = {e: k for k, e in enumerate(big)}

        def bmul(a, b):
            return ((a[0] + b[0]) % 4, d8mul(a[1], b[1]))
        z = (2, 2)  # (2 in C4, r^2 in D8)
        cosets: dict = {}
        reps: list = []
        for g in big:
            cs = frozenset({g, bmul(g, z)})
            if cs not in cosets:
                cosets[cs] = len(reps)
                reps.append(g)
        # elements are coset indices 0..15; identity is the coset of (0,0)
        n = len(reps)
        assert n == 16

        def comul(a, b):
            prod = bmul(reps[a], reps[b])
            return cosets[frozenset({prod, bmul(prod, z)})]
        return list(range(n)), comul, cosets[frozenset({(0, 0), z})]
    if name in ("F20", "C7:C3", "C5:C4", "SD16", "M16", "C4:C4"):
        m, k, act = {"F20": (5, 4, 2), "C7:C3": (7, 3, 2),
                     "C5:C4": (5, 4, 2), "SD16": (8, 2, 3),
                     "M16": (8, 2, 5), "C4:C4": (4, 4, 3)}[name]
        elems = [(x, j) for j in range(k) for x in range(m)]

        def smul(a, b):
            x1, j1 = a
            x2, j2 = b
            return ((x1 + pow(act, j1, m) * x2) % m, (j1 + j2) % k)
        return elems, smul, (0, 0)
    raise SystemExit(f"verifier cannot build group {name!r}")


def _sign(p: tuple[int, ...]) -> int:
    s = 1
    for i in range(len(p)):
        for j in range(i + 1, len(p)):
            if p[i] > p[j]:
                s = -s
    return s


def main() -> None:
    witness = json.loads(Path(sys.argv[1]).read_text())
    name, n = witness["group"], witness["n"]
    winner = witness["winner"]
    strategy: dict[str, int] = witness["strategy"]
    gn, mul, inv = build_group(name)
    assert gn == n, "group order mismatch"
    sys.setrecursionlimit(50_000)

    def skey(pos: int, vis: frozenset[int], used: frozenset[int]) -> str:
        row = mul[inv[pos]]
        t = ",".join(map(str, sorted(row[v] for v in vis)))
        d = ",".join(map(str, sorted(used)))
        return f"{t}|{d}"

    stats = {"leaves": 0, "maxdepth": 0, "states": 0}
    memo: set = set()

    def legal(pos: int, vis, used):
        return [y for y in range(n)
                if y not in vis and mul[inv[pos]][y] not in used]

    def walk(pos: int, vis: frozenset[int], used: frozenset[int],
             depth: int) -> None:
        mkey = (pos, vis, used)
        if mkey in memo:
            return
        memo.add(mkey)
        stats["states"] += 1
        winner_to_move = (depth % 2 == 0) == (winner == "W")
        moves = legal(pos, vis, used)
        if winner_to_move:
            # (ii) strategy must name a move; (i) it must be legal
            sk = skey(pos, vis, used)
            assert sk in strategy, f"strategy undefined at depth {depth}: {sk}"
            step = strategy[sk]
            y = mul[pos][step]
            assert y not in vis, f"illegal strategy move (position) at {sk}"
            assert step not in used and step != 0, \
                f"illegal strategy move (step) at {sk}"
            walk(y, vis | {y}, used | {step}, depth + 1)
        else:
            if not moves:
                # (iii) opponent stuck; (iv) parity: winner==W <=> depth odd
                assert (depth % 2 == 1) == (winner == "W"), "parity violation"
                stats["leaves"] += 1
                stats["maxdepth"] = max(stats["maxdepth"], depth)
                return
            for y in moves:
                walk(y, vis | {y}, used | {mul[inv[pos]][y]}, depth + 1)

    walk(0, frozenset({0}), frozenset(), 0)
    print(f"PASS n={n} group={name} winner={winner} "
          f"states={stats['states']} leaves={stats['leaves']} "
          f"maxdepth={stats['maxdepth']}")


if __name__ == "__main__":
    main()
\end{lstlisting}

\end{document}